\documentclass[preprint,12pt]{elsarticle}

\usepackage{amssymb}

\usepackage{array}
\usepackage{multirow}

\usepackage{latexsym}
\usepackage{amsmath}
\usepackage{mathrsfs}
\usepackage[mathscr]{euscript}
\usepackage{graphicx}
\usepackage{url}
\usepackage{upgreek}
\usepackage{microtype}
\usepackage{stmaryrd}
\usepackage{mathtools}
\usepackage{xcolor}
\usepackage{caption}
\usepackage[all]{xy}
\usepackage[margin=1in]{geometry}
\usepackage{epsfig}
\usepackage{pgf,tikz}
\usepackage{multicol}
\usepackage{pgfplots}

\usepackage{amsthm}

\usepackage{hyperref}
\usepackage{algpseudocode}
\usepackage{algorithm}

\newtheorem{theorem}{Theorem}[section]
\newtheorem{lemma}[theorem]{Lemma}
\newtheorem{proposition}[theorem]{Proposition}
\newtheorem{remark}[theorem]{Remark}

\newtheorem{corollary}[theorem]{Corollary}
\newtheorem{example}[theorem]{Example}

\newtheorem{problem}[theorem]{Problem}
\allowdisplaybreaks

\begin{document}

\begin{frontmatter}

\title{Palindromes, conjugates, antimorphisms, and periodic even functions}

\author[lab1]{James Currie}
\ead{j.currie@uwinnipeg.ca}

\author[lab1]{Anuran Maity}
\ead{anuran.maity@gmail.com}

\author[lab1]{Narad Rampersad}
\ead{n.rampersad@uwinnipeg.ca}

\address[lab1]{Department of Mathematics and Statistics,
	 University of Winnipeg, Winnipeg, Canada}

\begin{abstract} 
Guo et al. proved that the number of palindromes occurring in the set of all conjugates of a word is bounded above by two. In this paper, we give an alternative solution to this problem in terms of translations of even periodic functions on ${\mathbb R}$. We also show that for an antimorphic involution $\theta$, the number of $\theta$-palindromes occurring in the set of all $\theta$-conjugates of a word $w$ is bounded above by five. A tight bound for this number is given when $w$ is a square.

\end{abstract}

\end{frontmatter}

\section{Introduction}
The notions of palindromes and conjugates are very important in combinatorics on words. A palindrome is a word that coincides with its reversal. A word $u$ is a conjugate of $w$ if $w = xy$ and $u = yx$ for some words $x, y$; equivalently, $u=ywy^{-1}$. 
Both palindromes and conjugates of words have been extensively studied in the literature, for example, see the book \cite{Lothaire97}. 
The study of palindromes has found applications in various areas such as biology, modeling quasi-crystals, string matching, and Diophantine approximation (\cite{de1997symmetry,hooda2011shape}). 
Conjugates also arise in several contexts, such as cryptography, DNA computing, data compression, and formal language theory (\cite{melanccon1989lyndon,simpson2008words}). 
In 2015, Guo et al. \cite{guo2015combinatorics} investigated the maximum number of palindromes occurring in the set of all conjugates of a word and proved that this number is bounded above by two. In addition, they provided a characterization of 
words for which the maximum is attained.

In DNA based computation, a word $y$ and its Watson-Crick complement $\theta_{WC}(y)$ encode the same information and help to form intra/inter-molecular hybridizations where $\theta_{WC}$ is an antimorphic involution over $\{A, T, G, C\}^*$ with $\theta_{WC}(A)=T$ and $\theta_{WC}(C)=G$.
A function  $\theta$ is 
an \textit{antimorphism}  on $\Sigma^{*}$ if $\theta(uv)=\theta(v) \theta(u)$ holds for all $u, v \in \Sigma^*$, and is 
an \textit{involution} on $\Sigma$ if $\theta(\theta(a))=a$ holds for all $a \in \Sigma$.
A lot of work has 
therefore
been done to generalize  classic combinatorics on words results to a setting involving antimorphic involutions. For example, see \cite{CZ12,kari2007involutively,kari2008watson,watson,LKari2010,kari2009pseudoknot,starosta2011theta}, etc.

Kari and Mahalingam \cite{watson} extended the idea of conjugates by defining the concept of \emph{$\theta$-conjugates} for an antimorphic involution $\theta$.  
A word $u$ is 
a $\theta$-conjugate of word $w$ if $w = xy$ and $u = \theta(y)x$ for some words $x, y$. The set of all $\theta$-conjugates of $w$ is denoted by $C_\theta(w)$. 
Several properties of $C_\theta(w)$ are studied in \cite{watson}, \cite{mahalingam2025watson} and \cite{mahalingam2022counting}. 
For an antimorphic involution $\theta$, the notion of $\theta$-palindrome was defined by Kari and Mahalingam \cite{watson} to appropriately generalize palindromes to the context of DNA computing. The notion was defined independently by Aldo and Alessandro \cite{de2006pseudopalindrome} where closure operators for $\theta$-palindromes were considered. A word $w$ is a $\theta$-palindrome if $w=\theta(w)$.
This notion plays a crucial role in fundamental biological processes, including DNA replication, transcription, and gene regulation.

Since $\theta$-conjugacy is not an equivalence relation \cite{watson}, the techniques of Guo et al. \cite{guo2015combinatorics} cannot be applied to determine the maximum number of $\theta$-palindromes in the set of $\theta$-conjugates of a word.
Mahalingam et al. \cite{mahalingam2022counting} discussed the maximum number of $\theta$-palindromes in the set of all $\theta$-conjugates of a word. They 
\begin{itemize}
    \item described the structure of words with at least one $\theta$-palindrome among their $\theta$-conjugates;
    \item showed that a $\theta$-palindrome $w$, has at most one $\theta$-conjugate (itself) which is a $\theta$-palindrome; 
    \item proved that when some letter of $w$ appears exactly once, word $w$ has at most 2 $\theta$-conjugates which are $\theta$-palindromes.
\end{itemize}
The second author \cite{maity2026bounds} proved that, in general, a word $w$ has no more than six $\theta$-conjugates which are $\theta$-palindromes.

In this paper, we improve this last bound from six to five.
Also, we give a tight bound of three when $w$ is a square. Finally, we give an alternative solution to the result of Guo et al. mentioned above in terms of functions on ${\mathbb R}$. This leads to questions about real functions, which we resolve via Abelian groups/vector spaces.

\section{Preliminaries}
An \textit{alphabet} $\Sigma$ is a finite non-empty set of symbols. 
A \textit{word} over $\Sigma$ is a finite sequence of symbols from $\Sigma$. We use $\Sigma^{*}$ to denote the set of all words over $\Sigma$ including the \textit{empty word} $\lambda$. Let  $\Sigma^{+}=\Sigma^* \setminus \{\lambda\}$. 
The \textit{length of a word}  $w$ is denoted by $|w|$.
The \textit{reversal} of $w=a_{1}a_{2} \cdots a_{n}$ where each $a_{i} \in \Sigma$ is defined to be $w^{R}=a_{n} \cdots a_{2} a_{1}$. 
A word $w$ is said to be a \textit{palindrome} if $w=w^{R}$. 
A word $w\in \Sigma^+$ is called \textit{primitive} if it cannot be written as a power of another word; that is, $w=u^n$ implies $n=1$ and $w=u$.
A word $u \in \Sigma^*$ is a \textit{factor} of $w$ if $w=xuy$ where $x, y \in \Sigma^*$. 
If $x= \lambda$ (resp. $y=\lambda$), then $u$ is a \textit{prefix} (resp. \textit{suffix}) of $w$. 
Also, if $x= \lambda$ and $u \neq w$ (resp. $y = \lambda$ and $u \neq w$), then $u$ is a \textit{proper prefix} (resp. \textit{proper suffix}) of $w$. 
A word $u$ is a \textit{border} of a word $w$ if $u$ is a nonempty proper prefix and nonempty proper suffix of $w$.
An integer $m \geq 1$ is a \textit{period} of a word $w = a_1 a_2 \cdots a_n$ where each $a_i \in \Sigma$, if $a_j = a_{j+m}$ for all $1 \leq j \leq n - m$.
If $w=xy$, we write $x=wy^{-1}$.  A word $u \in \Sigma^*$ is a \textit{conjugate} of $w \in \Sigma^*$ if
$w=x y$ and $u= y x$ for some $x, y \in \Sigma^*$, equivalently, if $u=ywy^{-1}$. We say that $u$ is the \textit{conjugate of $w$ by $y$}.

A function  $\theta: \Sigma^* \rightarrow \Sigma^*$ is an \textit{antimorphism}  if $\theta(uv)=\theta(v) \theta(u)$ for all $u, v \in \Sigma^*$, and an \textit{involution} if $\theta(\theta(x))=x$ for all $x \in \Sigma^*$. 
An antimorphism $\theta$ that is an involution is called an \textit{antimorphic involution}. If $\theta$ is an antimorphic involution, then  $|x|=|\theta(x)|$ for all $x\in\Sigma^*$.

\textbf{Throughout this paper, $\theta$ is an antimorphic involution.
}
A word $w$ is called a \textit{$\theta$-palindrome} if $w = \theta(w)$. 
The set of all $\theta$-palindromes over $\Sigma^*$ is denoted by $\textup{P}_\theta$.
A word $u$ is a \textit{$\theta$-conjugate} of a word $w$ if
$w=xy$ and $u=\theta(y)x$ for some $x, y \in \Sigma^*$. The set of all $\theta$-conjugates of $w$ is denoted by $C_{\theta}(w)$.

We recall some basic results from the literature.

\begin{lemma} \label{primary_lemma_1}\cite{Schutz62}
Let $u,v,w \in \Sigma^{+}$.
\begin{itemize}
     \item If $uv=vu$, then $u$ and $v$ are powers of a common primitive word. 
     \item If $uv=vw$, then for some $k \geq 0$, $x \in \Sigma^{+}$ and $y \in \Sigma^{*}$, $u=xy$, $v=(xy)^{k}x$, $w=yx$.
 \end{itemize}
\end{lemma}

\begin{corollary}\label{primitive conjugates}
Let $v$ be primitive. Then the conjugates of $v$ are primitive. If $y$ is a suffix of $v$ with $0<|y|<|v|$, then $yvy^{-1}\ne v$.
\end{corollary}




\begin{theorem}\label{FineandWilf}\cite{fine1965uniqueness} (Fine and Wilf)
    Let $w$ be a word having periods $k$ and $\ell$. If $|w| \geq k +\ell - \gcd(k,\ell)$, then $\gcd(k,\ell)$ is also a period of $w$.
\end{theorem}

\begin{lemma}\cite{three_squre_Lemma} (Three Squares Lemma)
Let $u^2, v^2,$ and $w^2$ be three prefixes (suffixes) of some string such that $w$ is primitive, $v \notin w^*$ and $|u| > |v| > |w|$. Then, $|u| \geq |v| + |w|$.
\end{lemma}

For all other concepts, the reader is referred to  Lothaire \cite{Lothaire97}.

\section{Prefixes, borders, and $\theta$-palindromes}

We give some results on borders, prefixes, and $\theta$-palindromes.
These are similar to their palindromic counterparts discussed in \cite{fici2014subquadratic}. We provide  proofs here for the sake of completeness.

\begin{lemma}\label{pre_lemma_1}
    Let $w$ be a word with a border $z$ such that $|w| \leq 2|z|$. Then $w \in \textup{P}_\theta$ if and only if $z \in \textup{P}_\theta$.
\end{lemma}

\begin{proof} This clearly holds if $|w|=2|z|$. Otherwise, $w=z_1 z_2 z_3$ where $z=z_1 z_2=z_2z_3$ for some $z_1, z_2, z_3 \in \Sigma^+$, so that
\begin{eqnarray*}
w=\theta(w) &\iff& z_1z_2z_3=\theta(z_3)\theta(z_2)\theta(z_1)\\
&\iff&z_1=\theta(z_3)\text{ (which is equivalent to $\theta(z_1)=z_3)$ and } z_2=\theta(z_2)\\
&\iff&\theta(z)=\theta(z_1z_2)=\theta(z_2)\theta(z_1)=z_2z_3=z.
\end{eqnarray*}
\end{proof}

\begin{lemma}\label{pre_lemma_2}
    Let $y$ be a proper prefix of a $\theta$-palindrome $x$. Then $|x|-|y|$ is a period of $x$ if and only if  $y$ is a $\theta$-palindrome. 
    In particular, $|x|-|y|$ is the smallest period of $x$ if and only if  $y$ is the longest $\theta$-palindromic proper prefix of $x$.
\end{lemma}


\begin{proof} Let $x=yz$. Without loss of generality, suppose $|y|\le|z|.$ (Otherwise replace $y$ and $z$ by $\theta(z)$ and $\theta(y)$, respectively, noting that $|x|-|y|$ is a period if and only if $|y|=|x|-|\theta(z)|$ is a period.) Then
\begin{eqnarray*}
|z|\text{ is a period of } x&\iff&y\text{ is a suffix of }x\\
&\iff&\theta(y)\text{ is a prefix of }\theta(x)=x\\
&\iff&\theta(y)=y.
\end{eqnarray*}
    
\end{proof}






\begin{lemma}\label{difference_theta pal_prefix}
Let $x \in \textup{P}_\theta$, let $y$ be the longest nonempty $\theta$-palindromic proper prefix of $x$, and let $z$ be the longest nonempty $\theta$-palindromic proper prefix of $y$. Let $x=yu$ and $y=zv$ for some nonempty words $u,v$. Then 
 \begin{enumerate}
     \item \label{point 1} $|u|\geq |v|$
     \item \label{point 2} if $|u| = |v|$, then $u=v$. 
     \item \label{point 3} if $|u| > |v|$, then $|u|>|z|$.
 \end{enumerate}
\end{lemma}




\begin{proof} We have $$x=\theta(x)=\theta(u)\theta(y) = \theta(u) y=\theta(u)zv=wv$$
where $w=\theta(u)z$.
\begin{enumerate}
\item  By Lemma \ref{pre_lemma_2}, $|u|$ is the smallest period of $x$ and $|v|$ is the smallest period of $y$. Since $x=yu$ and $|u|$ is a period of $x$, we see that $|u|$ is also a period of $y$. This means $|v| \leq |u|$.

\item If  $|u|=|v|$ then since $u$ and $v$ are suffixes of $x$, we have $u=v$.
     
\item If $|u|>|v|$, then $|w|=|u|+|z|>|zv|=|y|$. For the sake of getting a contradiction, assume that $|u|\leq |z|$. Then $|w| \leq 2|z|$. Since $z$ is a proper border of $w$, by Lemma \ref{pre_lemma_1} we conclude that $w\in \textup{P}_\theta$. This contradicts the fact that $y$ is the longest $\theta$-palindromic prefix of $x$.
\end{enumerate}
\end{proof}

\section{Maximum number of $\theta$-palindromes in $\theta$-conjugates}\label{main section}


In this section, we prove that the maximum number of $\theta$-palindromes in the set of all $\theta$-conjugates of a word is bounded above by five.
We begin with some known results, which we prove here for completeness.

Mahalingam et al. \cite{mahalingam2022counting} proved the following when $w$ is a $\theta$-palindrome.
\begin{lemma}[\cite{mahalingam2022counting}]\label{w_isthetapal}
The set  $C_\theta(w)$ for a $\theta$-palindrome $w$ contains exactly one $\theta$-palindrome, which is $w$ itself.
\end{lemma}

\begin{proof} Suppose $w=uv$ is a $\theta$-palindrome and $\theta(v)u$ is a $\theta$-palindrome. We show that $w=\theta(v)u$.

We have assumed
\begin{equation}\label{w}  
\theta(v)\theta(u)=uv\end{equation}
\begin{equation}\label{theta(v)u}
\theta(u)v=\theta(v)u
\end{equation}

If $|v|=0$ we are done. Otherwise, we use induction on $|u|$.
If $|u|\le|v|$, from (\ref{theta(v)u}), we see that $\theta(u)$ is a prefix of $\theta(v).$ From (\ref{w}), $u$ is a also prefix of $\theta(v)$. Since $|u|=|\theta(u)|$, we have $u=\theta(u)$. Then
$$uv=\theta(u)v=\theta(v)u,$$
by (\ref{theta(v)u}), and we are done.

On the other hand, if $|u|>|v|>0$, from (\ref{theta(v)u}), we see that $v$ is a suffix of $u$ and write $u=u'v$. Then
\begin{eqnarray*}
\theta(v)u'v&=&\theta(v)u\\
&=&\theta(u)v\text{ by  (\ref{theta(v)u})}\\
&=&\theta(u'v)v\\
&=&\theta(v)\theta(u')v
\end{eqnarray*}
which implies $u'=\theta(u')$.

Now
\begin{eqnarray*}
\theta(u')vv&=&u'vv,\text{ since }\theta(u')=u'\\
&=&uv\\
&=&\theta(v)\theta(u)\text{ by (\ref{w})}\\
&=&\theta(v)\theta(u'v)\\
&=&\theta(v)\theta(v)\theta(u')\\
&=&\theta(vv)\theta(u')\\
&=&\theta(vv)u',
\end{eqnarray*}
since $\theta(u')=u'$. Letting $U=u'$ and $V=vv$, we write this as 
\begin{equation}\tag{\ref{theta(v)u}$'$}
\theta(U)V=\theta(V)U
\end{equation}
We also have
\begin{equation}\tag{\ref{w}$'$}
UV=\theta(V)\theta(U)
\end{equation}
since $UV=w=\theta(w)=\theta(UV)=\theta(V)\theta(U).$
Since $U$ is shorter than $u$, the result follows by induction. 
\end{proof}

Therefore, to prove our bound, we now discuss the maximum number of $\theta$-palindromes in the set of all $\theta$-conjugates of a word $w$ when $w$ is not a $\theta$-palindrome. 

The structure of words with at least one $\theta$-palindrome among their $\theta$-conjugates is studied in \cite{mahalingam2022counting}.
\begin{lemma}[\cite{mahalingam2022counting}]\label{previous result_0}
    For $w = uv$, if $\theta(v)u$ is a $\theta$-palindrome in $C_\theta(w)$, then $w$ is of the form $uxu$ or $xv v$ where $u, v \in \Sigma^*$ and $x \in \textup{P}_\theta$.
\end{lemma}
\begin{proof} We have
$\theta(v)u=\theta(\theta(v)u)=\theta(u)v.$ Suppose $|u|\le |v|$. Since $u$ is a suffix of $\theta(u)v$ and $|u|\le|v|$, we can write $v=xu$ so that $w=uv=uxu.$ Then
\begin{eqnarray*}
\theta(u)\theta(x)u&=&\theta(xu)u\\
&=&\theta(v)u\\
&=&\theta(u)v\\
&=&\theta(u)xu,
\end{eqnarray*}
implying $\theta(x)=x.$

On the other hand, if $|v|\le|u|$, then $\theta(v)$ is a prefix of $\theta(u)$, so we can write
$\theta(u)=\theta(v)\theta(x)$ for some $x$. Then $u=xv$, so that $w=uv=xvv$ and
\begin{eqnarray*}
\theta(v)\theta(x)v&=&\theta(xv)v\\
&=&\theta(u)v\\
&=&\theta(v)u\\
&=&\theta(v)xv,
\end{eqnarray*}
again implying $\theta(x)=x.$
\end{proof}
\begin{lemma}
The converse of Lemma \ref{previous result_0} is also true. Suppose $x\in\textup{P}_\theta$.
\begin{enumerate}
\item If $w$ is of the form $uxu$ where $u\in \Sigma^*$, write $w=uv$ with $v=xu$. Then $\theta(v)u\in C_\theta(w)$ is a $\theta$-palindrome.
\item If $w$ is of the form $xvv$ where $v\in \Sigma^*$, write $w=uv$, where $u=xv$. Then $\theta(v)u\in C_\theta(w)$ is a $\theta$-palindrome.
\end{enumerate}
\end{lemma}
\begin{proof} 
\begin{enumerate}
    \item If $v=xu$ then 
\begin{eqnarray*}
\theta(\theta(v)u)&=&\theta(u)v\\
 &=&\theta(u)xu\\
 &=&\theta(u)\theta(x)u\\
 &=&\theta(xu)u\\
 &=&\theta(v)u
 \end{eqnarray*}
    \item If $u=xv$ then 
\begin{eqnarray*}
\theta(\theta(v)u)&=&\theta(u)v\\
 &=&\theta(xv)v\\
 &=&\theta(v)\theta(x)v\\
 &=&\theta(v)xv\\
 &=&\theta(v)u
 \end{eqnarray*}

\end{enumerate}     
\end{proof}
Therefore, to 
determine 
the maximum number of $\theta$-palindromes in $C_\theta(w)$ when $w \notin \textup{P}_\theta$, it is enough to 
count
the maximum number of distinct representations of $w = uv$ of the form $uxu$ or $xv v$ where $u, v \in \Sigma^*$ and $x \in \textup{P}_\theta$.
In this direction, the authors of \cite{mahalingam2022counting} showed the following:

\begin{lemma}[\cite{mahalingam2022counting}]\label{previous result_1}
    If $w
    \notin \textup{P}_\theta$, then $w$ can have 
    at most
    one 
    representation 
    of the form $w=uxu$ where $u \in \Sigma^*$, $x \in \textup{P}_\theta$.
\end{lemma}
\begin{proof} Suppose $w=uxu=vyv$ where both $x$ and $y$ are $\theta$-palindromes and $|x|<|y|$:
\begin{center}
    $\begin{array}{|ccccc|}\hline
    \multicolumn{2}{|c|}{~u~}&x&\multicolumn{2}{|c|}{~u~}\\\hline
    v&\multicolumn{3}{|c|}{~~y~~}&v\\\hline
    \end{array}$
\end{center}  
As $x$ and $y$ are centered in $w$, write $u=vy'=y^{\prime\prime}v$ where $y=y'xy^{\prime\prime}$ and $|y'|=|y^{\prime\prime}|$. Since $y$ is a $\theta$-palindrome, $\theta(y^{\prime\prime})x\theta(y')=y'xy^{\prime\prime}$, so that $\theta(y')=y^{\prime\prime}$. 

From $y^{\prime\prime}v=vy'$, by the second part of Lemma~\ref{primary_lemma_1}, we can write $y^{\prime\prime}=ab$, $v=(ab)^ka$, $y'=ba$ for some $k \geq 0$, $b \in \Sigma^*$, and $a \in \Sigma^+$. Since 
\begin{eqnarray*}
\theta(a)\theta(b)&=& \theta(ba)\\
&=&\theta(y')\\
&=&y^{\prime\prime}\\
&=&ab,\end{eqnarray*}
we have $\theta(a)=a$ and $\theta(b)=b$. It follows that
$v=(ab)^ka$ is a $\theta$-palidrome, so that 
$w=vyv$ is a $\theta$-palindrome, a contradiction.
\end{proof}

For $w \notin \textup{P}_\theta$, we now 
consider the maximum number of distinct representations of $w$ of the form $w=xv v$ where $v \in \Sigma^*$ and $x \in \textup{P}_\theta$.

\begin{proposition}\label{main_theorem_1}
     If $w \notin \textup{P}_\theta$, then $w$ can have at most two distinct representations of the form $w=x \alpha \alpha$ where $x \in \textup{P}_\theta $  and  $|\alpha| \ge  \frac{|w|}{4}$.
\end{proposition}

\begin{proof}
Let $w = z\gamma \gamma  = y \beta \beta = x \alpha \alpha $ where $x, y, z$ are $\theta$-palindromes and $|\gamma| > |\beta| > |\alpha| \ge \frac{|w|}{4}$.
Since $\gamma\gamma$ is a suffix of $w$, we must have $|\gamma|\le|w|/2\le|\alpha\alpha|$. Then $\alpha\alpha$ is at least as long a suffix of $w$ as $\gamma$, so that $\gamma$ is a suffix of $\alpha\alpha$. Similarly, $\beta$ is a suffix of $\alpha\alpha$. In the same way, $\gamma$ is a suffix of $\beta\beta$ so that $|\beta|$ is a period of $\gamma$. Since $y$ and $x$ are prefixes of $w$ with $|y|=|w|-2|\beta|<|w|-2|\alpha|=|x|$, word $y$ is a prefix of $x$, and we can write $x=yu$. Since $x$ and $y$ are $\theta$-palindromes, $|u|=|x|-|y|$ is a period of $x$ by Lemma~\ref{pre_lemma_2}.

Write $\alpha=p^\ell$ for some primitive word $p$ and positive integer $\ell$. Since $|p|$ is a period of $\alpha$, and both $\beta$ and $\gamma$ are suffixes of $\alpha^2$, we see that $|p|$ is a period of $\beta$ and $\gamma$. Since $p$ is primitive, $|p|$ is the smallest divisor of $|p|$ which is a period of $\alpha$, $\beta$, or $\gamma$. 
Word $w$ ends in $\alpha^2=p^{2\ell}$, so certainly $w$ ends in $p^2$. 

If $\beta\notin p^*$, then applying the Three Squares Lemma to $p^2$, $\beta^2$, and $\gamma^2$, we have $|\gamma|>|\beta|+|p|$. Since $|p|$ and $|\beta|$ are periods of $\gamma$, we can then apply Fine and Wilf and we see that $\gcd(|p|,|\beta|)$ is a period of $\gamma$. This forces $\gcd(|p|,|\beta|)=|p|$; word $p$ is primitive, so no smaller divisor of $|p|$ can be  a period of $\gamma$. This means that $|p|$ divides $|\beta|$, so that $\beta\in p^*$, a contradiction to our assumption that $\beta\notin p^*$. 

However, if $\beta \in p^*$, then $u \in p^*$, as $\alpha \in p^*$ and $y\beta\beta=x\alpha\alpha=yu\alpha\alpha \implies \beta\beta=u\alpha\alpha$.
 Since $|u|$ is a period of $x = yu$ and $u \in p^*$, we have $x= p'' p^{i}$ for some $i \geq 1$ and $p = p' p''$.  Since $x$ is a $\theta$-palindrome, 
 $$p'' (p'p'')^{i} = x=\theta(x) =  (\theta(p'')\theta(p'))^{i} \theta(p'').$$ 
 Since $i \geq 1$, we have $p', p'' \in \textup{P}_\theta$.
Then as $w=x \alpha \alpha = p'' p^j$ for some $j \geq 1$, we have 
      $w$ is a $\theta$-palindrome. This is a contradiction.

\end{proof}


\begin{proposition}\label{main_proposition_2}
   If $w \notin \textup{P}_\theta$, then $w$ can have at most two distinct representations of the form $w=x \alpha \alpha$ where $x \in \textup{P}_\theta $  
   and  $|\alpha| <\frac{|w|}{4}$.
\end{proposition}

\begin{proof} 
%





      
       Let $w = z\gamma \gamma  = y \beta \beta = x \alpha \alpha $ where $x, y, z$ are $\theta$-palindromes and $\frac{|w|}{2} < |z|<|y|<|x|$.
   Let $y=zv$ and $x=yu$ for some $v, u \in \Sigma^+$.

    Let $p_1, p_2, \cdots, p_k$ be the distinct nonempty $\theta$-palindromes which are prefixes of $x$ with length at least $|z|$, arranged in order of increasing length.
Then for $1\le i<k$, word $p_i$ is the longest $\theta$-palindrome which is a proper prefix of $p_{i+1}$, and we be able to apply Lemma \ref{difference_theta pal_prefix} several times. We have
$p_1=z$, $p_k=x$, and $p_{\ell+1}=y$ for some integer $1\le\ell<k.$
Write $p_{i+1}=p_ih_i$ for $1\le i<k$. 
By Lemma \ref{difference_theta pal_prefix}(\ref{point 1}), we have $|h_1| \leq |h_2| \leq \cdots \leq |h_{k-1}|$. 
Also, $v= h_1 h_2 \cdots h_l$,  $u= h_{l+1} h_{l+2} \cdots h_{k-1}$.

For $1\le i<k-1$, we must have $|h_{i+1}|=|h_i|.$ Otherwise, by Lemma \ref{difference_theta pal_prefix}(\ref{point 3}), we have 
$|h_{i+1}|>|p_i|.$ This would force 
$|w|\ge|p_{i+1}h_{i+1}|>2|p_i|>2|z|> |w|$, which is impossible.
Therefore, by Lemma \ref{difference_theta pal_prefix}(\ref{point 2}), the $h_i$ are all equal, and we can write
$$h_1 = h_2 = \cdots = h_{k-1}=q.$$
      Then $y=z q^\ell$ and $x=y q^{k-1-\ell}=y q^m$ where $m=k-1-\ell$.

      If $\ell$ is even, then $\ell=2\ell_1$ for some $\ell_1 \geq 1$. Then
      \begin{equation}\label{equation_3}
          q^{2\ell_1} \beta \beta = \gamma \gamma
      \end{equation}

From Equation~\eqref{equation_3} we see that $q^{\ell_1}\beta\beta q^{\ell_1}$ is a conjugate of $\gamma\gamma$, and hence is a square.
Thus, we have $q^{\ell_1}\beta = \beta q^{\ell_1}$, and so by Lemma~\ref{primary_lemma_1}, the words $q$ and $\beta$
are both powers of a common primitive word $g$.  Now consider the word $y=zq^\ell$.  Since $z$ is a $\theta$-palindromic prefix
of the $\theta$-palindrome $y$, Lemma~\ref{pre_lemma_2} implies that $|y|-|z|$ is a period of $y$.  The length-$(|y|-|z|)$ suffix of
$y$ is $q^\ell$, and since $q$ is a power of $g$, we can therefore write $y$ in the form $y=g_2 g^{j'}$ for some $j'\geq 1$ where $g=g_1 g_2$.
Now, since $y \in \textup{P}_\theta$, we have $y=\theta(y)$; i.e., $g_2 g^{j'} = \theta(g)^{j'} \theta(g_2)$. It follows that $g_1, g_2 \in P_\theta$.
Finally, since $w=y\beta\beta$ and $\beta$ is a power of $g$, we have $w=y\beta \beta = g_2 g^{j''}$ for some $j'' \geq 3$.
Since $g_1, g_2 \in P_\theta$, we see that $w \in \textup{P}_\theta$, which is a contradiction.

If $m$ is even, then we apply the same argument to the factorizations $w=y \beta \beta$ and $w=x\alpha\alpha=yq^m\alpha\alpha$.

If both $\ell$ and $m$ are odd, then we apply the same argument to the factorizations $w= z \gamma \gamma$ and $w = x\alpha\alpha= z q^{\ell+m}\alpha\alpha$.
In this case, the analogue to Equation~\eqref{equation_3} is $q^{\ell+m}\alpha\alpha=\gamma \gamma$, noting that in this case $\ell+m$ is even.

In all cases we obtain a contradiction, which completes the proof.

Therefore, $w$ can have at most two distinct representations of the form $w=x \alpha \alpha$ where $x \in \textup{P}_\theta $  and  $|\alpha| < \frac{|w|}{4}$.





        

\end{proof}








We now present some examples of $w \notin \textup{P}_\theta$ admitting distinct factorizations of the form $xvv$, where $v \in \Sigma^*$ and $x \in \textup{P}_\theta$. These examples show that Proposition~\ref{main_theorem_1} and Proposition~\ref{main_proposition_2} are tight.
\begin{example}\label{example1}
    Consider $a, b ,c \in \Sigma$ such that $\theta(a)=b, \theta(b)=a$ and $\theta(c)=c$.
    \begin{enumerate}
        \item Let $w= (cab ab cab)^2 \notin P_\theta$. Then for $x_1 = \lambda$, $v_1= cab ab cab$, $x_2 = c ab ab c$ and $v_2 = ab cab$, we have $w=x_1 v_1 v_1 = x_2 v_2 v_2$ where each $x_i \in P_\theta$ and each $|v_i| \ge  \frac{|w|}{4}$.



        \item Let $w= (ba c^4 ba c^2)^2 \notin P_\theta$. Then for $v_1=ba c^4 ba c^2, x_1=\lambda, x_2= ba c^4 ba c^2 ba c^4 ba, v_2=c, x_3 = ba c^4 ba, v_3 = c^2  ba c^2 $, we have $w=x_1 v_1 v_1 = x_2 v_2 v_2 = x_3 v_3 v_3$ where each $x_i \in P_\theta$, $|v_1| \geq  \frac{|w|}{4}$, $|v_2| < \frac{|w|}{4}$, and $|v_3| \geq \frac{|w|}{4}$.\label{4thexample22}

    \end{enumerate}
\end{example}

From Propositions \ref{main_theorem_1} and \ref{main_proposition_2}, we obtain the following: 
\begin{theorem}\label{main_theorem}
    A word $w \notin \textup{P}_\theta$ can have at most four representations in the form $w=xuu$ where $x \in \textup{P}_\theta$ and $u \in \Sigma^+$.
\end{theorem}
In Example \ref{example1}(\ref{4thexample22}), we gave an example of a word with three distinct representations in the form $w=xuu$ where $x \in \textup{P}_\theta$ and $u \in \Sigma^+$. Currently, we do not have an example of a word with four such distinct representations.

From Lemmas \ref{w_isthetapal}, \ref{previous result_0}, \ref{previous result_1}, and Theorem \ref{main_theorem}, we have the following theorem. 

\begin{theorem}\label{w_is not_thetapal}
    If $w \notin \textup{P}_\theta$, then $C_\theta(w)$ can contain at most five distinct $\theta$-palindromes.
\end{theorem}

In Example \ref{example1}(\ref{4thexample22}), we have checked that three distinct representations of $w$ in the form $w=xuu$ where $x \in \textup{P}_\theta$ and $u \in \Sigma^+$ give three distinct $\theta$-palindromes in $C_\theta(w)$. Currently, we do not have an example of a word $w$ with five distinct $\theta$-palindromes in $C_\theta(w)$.

Our lower bounds in Example \ref{example1} come from squares, so it might be reasonable to search for squares giving even better bounds. We show in the next section that this is impossible.

\section{A special case: when $w \notin P_\theta$ is a square}

If $w$ is a $\theta$-palindrome then it has at most one $\theta$-conjugate which is a $\theta$-palindrome (Lemma~\ref{w_isthetapal}).  Then $w$ has at most five $\theta$-conjugates which are $\theta$-palindromes, corresponding to representations $w=utu$ or $w=xvv$ as in Lemma~\ref{previous result_0}. We have shown that:
\begin{enumerate}
    \item Word $w$ can have at most one representation of the form $w=utu$ where $u \in \Sigma^*$ and $t \in \textup{P}_\theta$.
    
    \item  Word $w$ can have at most two distinct representations of the form $w=x \alpha \alpha$ where $x \in \textup{P}_\theta $  and  $|\alpha| \ge  \frac{|w|}{4}$.
    
    \item  Word $w$ can have at most two distinct representations of the form $w=x \alpha \alpha$ where $x \in \textup{P}_\theta $  and  $|\alpha| < \frac{|w|}{4}$.
\end{enumerate}

For the remainder of this section, suppose $w=v^2$ is not a $\theta$-palindrome and let $n=|v|$.
Setting $v=u$, $t=\lambda$ gives a representation of type 1 above. The corresponding $\theta$-palindrome is $\theta(v)v$. However, setting 
$x=\lambda$, $\alpha=v$ gives a representation of type 2 above with the same corresponding $\theta$-palindrome. 
This means that $w$ can  have at most four $\theta$-conjugates; we can ignore the representation $w=utu$ and count only the representations of the form $w=x\alpha\alpha$.

When we count the representations $w=x\alpha\alpha$, we find that there are at most three: If $v$ is primitive, there is only one 
representation $w=x \alpha \alpha$ where $x \in \textup{P}_\theta $  and  $|\alpha| <  \frac{n}{2}$. If $v$ is not primitive, there is only one 
representation $w=x \alpha \alpha$ where $x \in \textup{P}_\theta $  and  $|\alpha| \ge  \frac{n}{2}$.


\begin{lemma}\label{special_1}
    If $v$ is a primitive word, then there is at most one representation of $w$ of the form $w=x \alpha \alpha $ with $|\alpha|< \frac{n}{2}$ where $x$ is a $\theta$-palindrome.
\end{lemma}
\begin{proof}
    If possible, let $w=v^2 = x_1 u_1 u_1 = x_2 u_2 u_2$ where $x_1, x_2 \in P_\theta$ and $1 \leq |u_1| < |u_2| < \frac{n}{2}$.
    Since $|v|=n$ and $2|u_1| < 2|u_2| < n$, both $u_1u_1$ and $u_2u_2$ are suffixes of $v$, i.e., $v = z_1 u_1u_1 = z_2 u_2u_2$ for some words $z_1, z_2$. Then $ x_1 u_1 u_1 = v^2 = z_1 u_1 u_1 z_1 u_1 u_1$, i.e., $x_1 = z_1 u_1 u_1 z_1$. Since $x_1 \in P_\theta$, we have $z_1, u_1 \in P_\theta$. Similarly, $z_2, u_2 \in P_\theta$. 
    Then $$u_1u_1z_1=\theta(u_1)\theta(u_1)\theta(z_1)=\theta(z_1u_1u_1)=\theta(v)=\theta(z_2u_2u_2)=\theta(u_2)\theta(u_2)\theta(z_2)=u_2u_2z_2.$$

Since   $u_1u_1z_1$ and $u_2u_2z_2$ are conjugates of $v$, they are both primitive words. However, 
$$u_1u_1z_1=u_1u_1z_1u_1u_1(u_1u_1)^{-1} = u_1u_1z_2u_2u_2(u_1u_1)^{-1}$$$$=u_1u_1(u_2u_2)^{-1}u_2u_2z_2u_2u_2(u_1u_1)^{-1}
=\left(u_2u_2(u_1u_1)^{-1}\right)^{-1}u_2u_2z_2\left(u_2u_2(u_1u_1)^{-1}\right).$$
Also, $0<|u_2u_2(u_1u_1)^{-1}|<|u_1u_1z_1| (=|v|).$
Then $u_1u_1z_1=u_2u_2z_2$ contradicts Corollary~\ref{primitive conjugates}.\end{proof}

\begin{lemma}\label{special_2}
    If $v$ is not a primitive word, the only representation $w=x \alpha \alpha $ with $x\in P_\theta$, $2|\alpha| \ge n$ has $x=\lambda$, $\alpha=v$.
\end{lemma}
\begin{proof}
    Let $v=z^m$ where $m \geq 2$ and $z$ is primitive. Let $\ell=|z|$. Then as $|v|=n$, we have $\ell \leq \frac{n}{2}$.
    If possible, let $w= x_1 u_1 u_1 $ where $x_1 \in \Sigma^+ \cap P_\theta$ and $\frac{n}{2}<|u_1|<n$. Since $u_1u_1$ is a suffix of $w$ and $2|u_1|>n$, word $u_1u_1$ has two periods: one is $|u_1|$ and another one is $\ell$. Since $\ell \leq \frac{n}{2}$, we have $\ell <|u_1|$. Then as $|u_1|+\ell \leq 2|u_1|$, by the Fine and Wilf theorem, we know that $\gcd(|u_1|, \ell)$ is also a period of $u_1u_1$. Since $z^m$ is a suffix of $u_1u_1$ and $z$ is primitive, we have $\ell = \gcd(|u_1|, \ell)$ and $u_1 =z^k$ for some $k$. Then as $v=z^m$ and $u_1u_1 = z^{2k}$, $x_1 = z^{2m-2k}$. Since $x_1 \in P_\theta$, we have $z \in P_\theta$. This implies $w=z^{2m} \in P_\theta$, which is a contradiction.
\end{proof}

    
        
              

    
        
              

\begin{example} \label{4thexample}
    Let $w= (ba c^4 ba c^2)^2 \notin P_\theta$ where  $\theta(a)=b, \theta(b)=a$ and $\theta(c)=c$. Clearly, $v=ba c^4 ba c^2$ is a primitive word.
    Then for 
    $x_1=\lambda$, $\alpha_1 = ba c^4 ba c^2$, 
    $x_2 = ba c^4 ba$, $\alpha_2 = c^2  ba c^2$, 
    $x_3= ba c^4 ba c^2 ba c^4 ba$, $\alpha_3=c$, we have $w= x_1 \alpha_1 \alpha_1 = x_2 \alpha_2 \alpha_2 =x_3\alpha_3\alpha_3$ where $x_1, x_2,x_3 \in P_\theta$, $|\alpha_1|,|\alpha_2|\ge\frac{|w|}{4}$, and $|\alpha_3|< \frac{|w|}{4}$. Each of these representations gives us a distinct $\theta$-palindrome in $C_\theta(w)$.
\end{example}

\begin{proposition}
    If $w\notin P_\theta$ is a square, then $C_\theta(w)$ can have at most three distinct $\theta$-palindromes. The bound three is optimal.
\end{proposition}

\section{A different approach to the problem of Guo et al.}

We have been studying the maximum number of $\theta$-palindromes in the set of all $\theta$-conjugates of a word. This generalizes the problem of Guo et al. \cite{guo2015combinatorics} of finding the maximum number of palindromes in the set of all conjugates of a word; Guo et al. proved that this number is two. The theorem of Fine and Wilf (Theorem~\ref{FineandWilf}\cite{fine1965uniqueness}) which we have used was originally stated in terms of periodic functions. Inspired by this original setting of Fine and Wilf, we reprove the bound of Guo et al. in the context of periodic functions. This leads to a different generalization of the original problem, which we solve.


Consider the alphabet $\Sigma=\{1,2,3,\ldots, k\}$. If $w=w_1w_2\cdots w_n$ is a non-empty word with the $w_i\in\Sigma$, define a function $f_w:{\mathbb R}\rightarrow {\mathbb R}$ such that $f_w$ is periodic with period $n$, and defined on $[0,n)$ by 
$$f_w(x)=\left\{\begin{array}{cc}
0,&x\in{\mathbb Z}\\
w_{\lceil x\rceil}, &x\not\in{\mathbb Z}\end{array}\right.$$

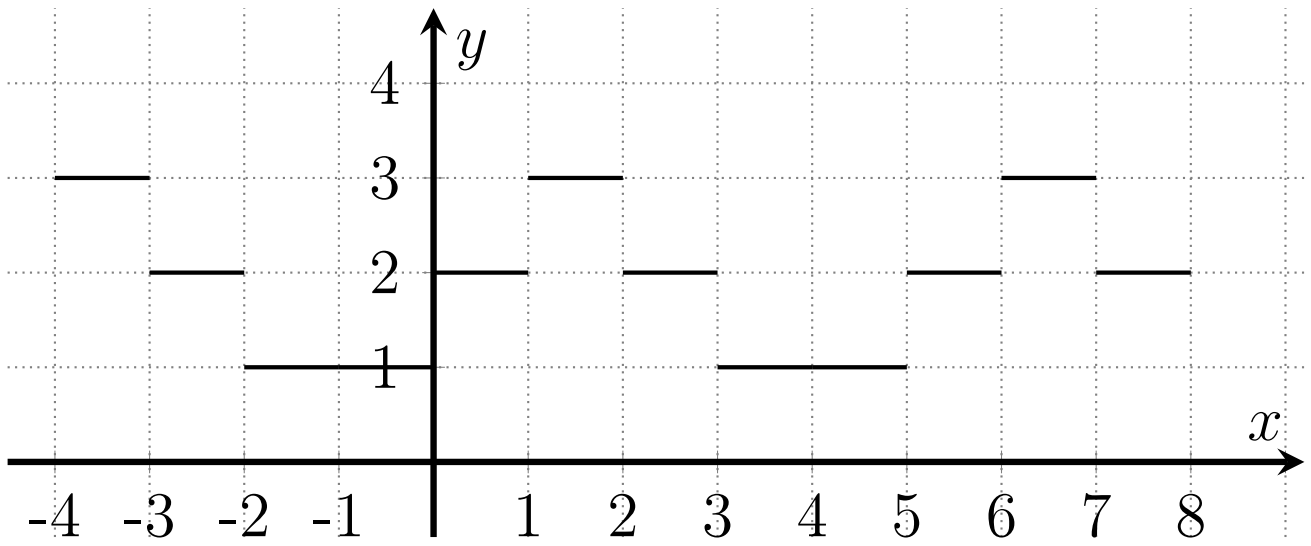
\begin{figure}
\begin{center}
\begin{tikzpicture}
[baseline=(current bounding box.north)]
\begin{axis}[
    axis equal,
    width=4in,
    height=2in,
    axis lines=middle,
    axis line style={very thick},
    grid style={thin,densely dotted,black!50},
    grid=major,
    xticklabels={-5,-4,-3,-2,-1,0,1,2,3,4,5,6,7,8},
    yticklabels={-1,0,1,2,3,4},
    xtick distance=1, ytick distance=1,
    xmin=-4.5, xmax=9.2,
    ymin=-0.2, ymax=4.2,
    xlabel=$x$,
    ylabel=$y$]
    \addplot[thick,
    -,
    domain=-4:-3,
   ] 
    (x,3);
\addplot[thick,
    -,
    domain=-3:-2,
   ]
        (x,2);
\addplot[thick,
    -,
    domain=-2:-1,
   ]
        (x,1);
\addplot[thick,
    -,
    domain=-1:0,
   ]
        (x,1);

    \addplot[thick,
    -,
    domain=0:1,
   ]
        (x,2);
\addplot[thick,
    -,
    domain=1:2,
   ]
        (x,3);
\addplot[thick,
    -,
    domain=2:3,
   ]
        (x,2);
\addplot[thick,
    -,
    domain=3:4,
   ]
        (x,1);

    \addplot[thick,
    -,
    domain=4:5,
   ]
        (x,1);
    \addplot[thick,
    -,
    domain=5:6,
   ]
        (x,2);
\addplot[thick,
    -,
    domain=6:7,
   ]
        (x,3);
\addplot[thick,
    -,
    domain=7:8,
   ]
        (x,2);
\end{axis}
\end{tikzpicture}
\end{center}
\caption{The function $f_{23211}$.}
\end{figure}

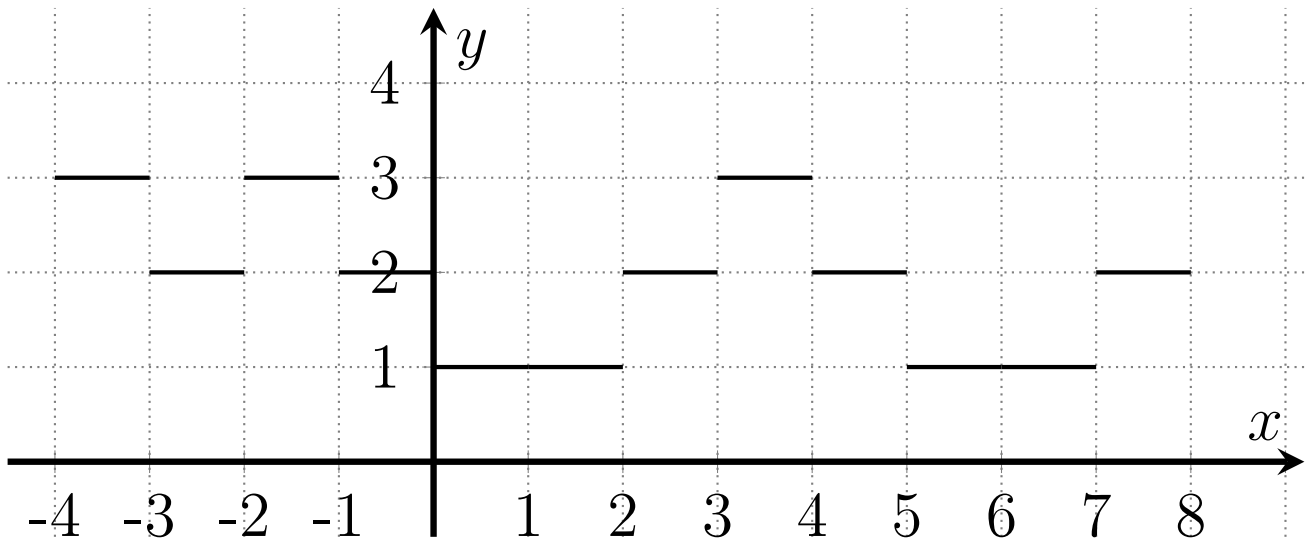
\begin{figure}
\begin{center}
\begin{tikzpicture}
[baseline=(current bounding box.north)]
\begin{axis}[
    axis equal,
    width=4in,
    height=2in,
    axis lines=middle,
    axis line style={very thick},
    grid style={thin,densely dotted,black!50},
    grid=major,
    xticklabels={-5,-4,-3,-2,-1,0,1,2,3,4,5,6,7,8},
    yticklabels={-1,0,1,2,3,4},
    xtick distance=1, ytick distance=1,
    xmin=-4.5, xmax=9.2,
    ymin=-0.2, ymax=4.2,
    xlabel=$x$,
    ylabel=$y$]
    \addplot[thick,
    -,
    domain=-4:-3,
   ] 
    (x,3);
\addplot[thick,
    -,
    domain=-3:-2,
   ]
        (x,2);
\addplot[thick,
    -,
    domain=-2:-1,
   ]
        (x,3);
\addplot[thick,
    -,
    domain=-1:0,
   ]
        (x,2);

    \addplot[thick,
    -,
    domain=0:1,
   ]
        (x,1);
\addplot[thick,
    -,
    domain=1:2,
   ]
        (x,1);
\addplot[thick,
    -,
    domain=2:3,
   ]
        (x,2);
\addplot[thick,
    -,
    domain=3:4,
   ]
        (x,3);

    \addplot[thick,
    -,
    domain=4:5,
   ]
        (x,2);
    \addplot[thick,
    -,
    domain=5:6,
   ]
        (x,1);
\addplot[thick,
    -,
    domain=6:7,
   ]
        (x,1);
\addplot[thick,
    -,
    domain=7:8,
   ]
        (x,2);
\end{axis}
\end{tikzpicture}
\end{center}
\caption{The function $f_{11232}=f_{23211^R}.$}
\end{figure}

Note that the map $w\mapsto f_w$ is not 1-1. For example, 
$f_{23211}=f_{2321123211}$.

The {\em reversal} of word $w=w_1w_2\cdots w_n$ is the word
$w^R=w_nw_{n-1}\cdots w_1$. We see that $f_{w^R}$ is given by
$$f_{w^R}(x)=f_w(-x).$$
Word $w$ is a {\em palindrome} if $w=w^R$. Thus $w$ is a palindrome if $f_w=f_w(-x)$, that is, if $f_w$ is an even function.

A {\em conjugate} of $w=w_1w_2\cdots w_n$ is a word
$sws^{-1}=w_mw_{m+1}\cdots w_nw_1w_2\cdots w_{m-1}$, where a suffix $s=w_mw_{m+1}\cdots w_n$ of $w$ is moved from the end of $w$ to the beginning. We see that $f_{sws^{-1}}$ satisfies
$$f_{sws^{-1}}(x)=f_w(x-|s|)$$
so that the graph of $f_{sws^{-1}}$ is obtained by translating the graph of $f_w$ to the right by $|s|$.
\begin{figure}
\begin{center}
\begin{tikzpicture}
[baseline=(current bounding box.north)]
\begin{axis}[
    axis equal,
    width=4in,
    height=2in,
    axis lines=middle,
    axis line style={very thick},
    grid style={thin,densely dotted,black!50},
    grid=major,
    xticklabels={-5,-4,-3,-2,-1,0,1,2,3,4,5,6,7,8},
    yticklabels={-1,0,1,2,3,4},
    xtick distance=1, ytick distance=1,
    xmin=-4.5, xmax=9.2,
    ymin=-0.2, ymax=4.2,
    xlabel=$x$,
    ylabel=$y$]
    \addplot[thick,
    -,
    domain=-4:-3,
   ] 
    (x,2);
\addplot[thick,
    -,
    domain=-3:-2,
   ]
        (x,3);
\addplot[thick,
    -,
    domain=-2:-1,
   ]
        (x,2);
\addplot[thick,
    -,
    domain=-1:0,
   ]
        (x,1);

    \addplot[thick,
    -,
    domain=0:1,
   ]
        (x,1);
\addplot[thick,
    -,
    domain=1:2,
   ]
        (x,2);
\addplot[thick,
    -,
    domain=2:3,
   ]
        (x,3);
\addplot[thick,
    -,
    domain=3:4,
   ]
        (x,2);

    \addplot[thick,
    -,
    domain=4:5,
   ]
        (x,1);
    \addplot[thick,
    -,
    domain=5:6,
   ]
        (x,1);
\addplot[thick,
    -,
    domain=6:7,
   ]
        (x,2);
\addplot[thick,
    -,
    domain=7:8,
   ]
        (x,3);
\end{axis}
\end{tikzpicture}
\end{center}
\caption{The function $f_{sws^{-1}}$ where $s$ is the suffix $1$ of $23211$.}
\end{figure}
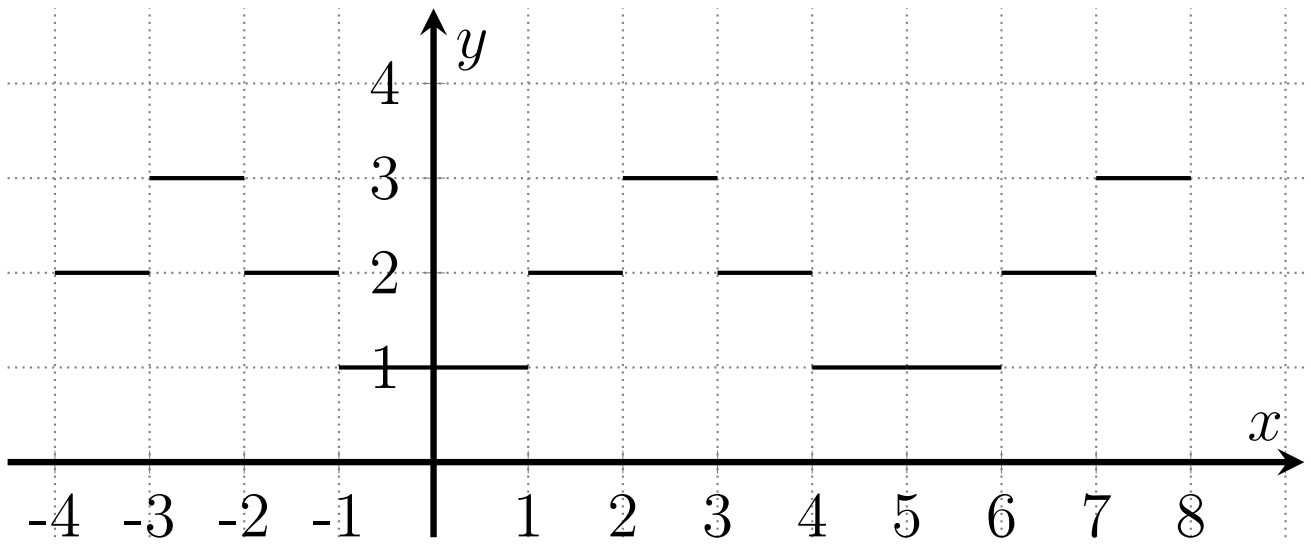

Let $f,g:{\mathbb R}\rightarrow {\mathbb R}$ be functions. Say that $g$ is a {\em translate} of $f$ if $g$ satisfies $g(x)=f(x-a)$ for some $a\in{\mathbb R}$. Recall that $g$ is {\em even} if $g(x)=g(-x)$ for 
every real $x$.

\begin{problem}\label{cardinalities} Let $f:{\mathbb R}\rightarrow{\mathbb R}$ be a function. What are the possible cardinalities of the set of even translates of $f$? 
\end{problem}

\begin{remark} The translate $f_{12321}$ of $f_{23211}$ in Figure~3 is even. In terms of words, the conjugate $12321$ of $23211$ is a palindrome. If we restrict the function $f$ in Problem~\ref{cardinalities} to be $f_w$ for some word $w$, and the shifts $a$ to be integers, then Problem~\ref{cardinalities} asks `How many distinct conjugates of $w$ are palindromes?' Using techniques from combinatorics on words, Guo et al.\cite{guo2015combinatorics} have shown the possible answers to be 0 or 2. We give a simple proof of this in a more general setting.
\end{remark}

For $p\in{\mathbb R}$, we say that $p$ is a {\em period} of $f$ if $f(x+p)=f(x)$ for all $x\in{\mathbb R}$. If $p$ and $q$ are periods of $f$, then so is $sp+qt$ whenever $s$ and $t$ are integers; thus, the periods of $f$ form a group under addition.
Let $P=\text{glb}\{p>0:p\text{ is a period of }f\}$. If $P>0$ we call $P$ the {\em fundamental period} of $f$. 
\begin{lemma}\label{multiple}
If $f$ has a fundamental period $P$ and $q$ is a period of $f$, then $P$ divides $q$.
\end{lemma}
\begin{proof}We have $|q|\ge (0)P$. Let $t$ be the greatest non-negative integer such that $|q|\ge tP$. Since $P$ and $q$ are periods of $f$, so is $|q|-tP$. We have $|q|-tP\ge 0$. If  $|q|-tP>0$, then $|q|-tP\ge P=\text{glb}\{p>0:p\text{ is a period of }f\}$. This means $|q|-(t+1)P=|q|-tP-P\ge P-P=0$, so that $(t+1)q\ge 0$, contradicting the maximality of $t$. We conclude that $|q|-tP=0$, so that $q$ is a multiple of $P$.
\end{proof}

In group-theoretic terms, if $P$ is the fundamental period of $f$, then the group of periods of $f$ is $\langle P\rangle$, the group generated by $P$.
\begin{remark} Two translates $g$ and $h$ of $f$, given by $g(x)=f(x-a)$ and
$h(x)=f(x-b)$ are distinct exactly when for some $x$ we have $h(x)\ne g(x)$, i.e.,
$f(x-a)\ne f(x-b)$. Thus $h$ and $g$ are distinct exactly when $a-b$ is not a period of $f$. Viewing ${\mathbb R}$ as an Abelian group under addition, $\langle P\rangle + a$ and $\langle P\rangle + b$ are different cosets of the quotient group 
${\mathbb R}/\langle P\rangle$.
\end{remark}
\begin{remark}\label{012}
In Problem~\ref{cardinalities}, three possible cardinalities are 0, 1, and 2, even if we insist that $f$ is periodic:
\begin{itemize}
\item For $P>0$, the function $f_0$ with period $P$ defined by
$$f_0(x)=x,0\le x<P$$ has no even translates.
\item The constant function $f_1(x)=1$ is even, and equal to all of its translates, so another possible cardinality is 1.
\item The even translates of $\cos x$ are precisely the functions $\cos x$ and $-\cos x$. 
\end{itemize}
\end{remark}

\begin{lemma}\label{2a} Suppose that $f$ is even. Then the translate $g$ of $f$ given by $g(x)=f(x-a)$ is even if and only if $f$ has period $2a$.
\end{lemma}
\begin{proof} We see that
\begin{eqnarray*}
g\text{ is even}&\iff&g(x)=g(-x),\text{ for all }x\in{\mathbb R}\\
&\iff&f(x-a)=f(-x-a),\text{ for all }x\in{\mathbb R}\\
&\iff&f(x-a)=f(-(-x-a)),\text{ for all }x\in{\mathbb R}\text{ since }f\text{ is even}\\
&\iff&f(x-a)=f(x+a),\text{ for all }x\in{\mathbb R}.
\end{eqnarray*}
\end{proof}
\begin{corollary} Suppose that $f$ is even. The set ${\mathcal T}=\{a:f(x-a)\text{ is even}\}$ forms a group under addition.
\end{corollary}
\begin{remark} Suppose $f$ is even, ${\cal P}$ is the group of periods of $f$, and ${\mathcal T}=\{a:f(x-a)\text{ is even}\}$. Then Problem~\ref{cardinalities} becomes `What are the possible cardinalities of the quotient group ${\cal T}/{\cal P}$?'.
\end{remark}
\begin{theorem}
\label{cardinalities theorem} Suppose $f:{\mathbb R}\rightarrow{\mathbb R}$ is periodic with fundamental period $P>0$. Then the number of distinct even translates of $f$ is 0  or 2. 
\end{theorem}
\begin{proof} We saw that both these cardinalities are possible in Remark~\ref{012}.

Suppose $f$ has at least one even translate. Replacing $f$ by this translate if necessary, suppose that $f$ is even. Suppose that $g$ is an even translate of $f$ given by $g(x)=f(x-a)$. Since $f$ has period $P$, we can assume without loss of generality that $0\le a <P$. By Lemma~\ref{2a}, function $f$ has period $2a$. By Lemma~\ref{multiple}, we know that $2a=kP$ for some integer $k$. Then
$$0\le k\frac{P}{2}<P$$ implying $k=0$ or 1. Conversely, by Lemma~\ref{2a}, both values of $k$ give even translates of $f$. Since $P/2$ is too small to be a period of $f$, $f(x-P/2)$ is distinct from $f$, so that the two values of $k$ give distinct translates.
\end{proof}

\begin{theorem}
\label{general cardinalities} Let  $n$ be a positive integer. There is a function $f:{\mathbb R}\rightarrow{\mathbb R}$ with exactly $2^n$  distinct even translates of $f$. 
\end{theorem}
\begin{proof} It is well-known that ${\mathbb R}$ is infinite-dimensional as a vector space over ${\mathbb Q}$.
Let ${\mathcal B}=\{\beta_1,\beta_2,\ldots,\beta_n\}\subseteq {\mathbb R}$ be a set of cardinality $n$ which is linearly independent over ${\mathbb Q}$. It follows that an element of $x\in{\mathbb R}$ has at most one representation of the form
$$x=\sum_{i=1}^nz_i\beta_i, z_i\in{\mathbb Z},$$
so that the group $${\mathcal T}=\{a:a=\sum_{i=1}^nz_i\beta_i, z_i\in{\mathbb Z}\}$$ is freely generated by the $\beta_i$, that is
$${\mathcal T}=\langle \beta_1,\beta_2,\ldots,\beta_n\rangle\cong {\mathbb Z}^n.$$
If $$x=\sum_{i=1}^nz_i\beta_i, z_i\in{\mathbb Z},$$
we call $z_i$ the $\beta_i$-coordinate of $x$.
Choose $\beta\in{\mathbb R}-{\mathcal T}$.
Denote the parity function on ${\mathbb Z}$ by $[z]$, so that
$$[z]=\left\{\begin{array}{ll}
0,&z\text{ is even;}\\
1,&z\text{ is odd.}
\end{array}
\right.$$
Define the function $f:{\mathbb R}\rightarrow{\mathbb R}$ by
$$f(x)=\left\{\begin{array}{ll}
\sum_{i=1}^n[z_i]\beta_i,&x\text{ can be written as }x=\sum_{i=1}^nz_i\beta_i, z_i\in{\mathbb Z}\\
\beta,&\text{ otherwise}.
\end{array}
\right.$$

If $p$ is a period of $f$, then $f(p)=f(0)=0$. By the definition of $f$ and the linear independence of the $\beta_i$, this means that $p$ has a representation 
$$p=\sum_{i=1}^np_i\beta_i, p_i\in{\mathbb Z}$$ where the $p_i$ are all even.
On the other hand, if $p$ has such a representation and 
$ x=y+p,$ then either 
\begin{itemize}
\item neither of $x$ and $y$ is in ${\mathcal T}$, so that $f(x)=f(y)=\beta$, or
\item both $x$ and $y$ are in ${\mathcal T}$, and their $\beta_i$-coordinates differ by $p_i$, and thus have the same parity, so that $f(x)=f(y)$.
\end{itemize}
We conclude that $p$ is a period of $f$. 

Thus the periods of $f$ are exactly the numbers  $p$ of the form
 $$p=\sum_{i=1}^n2z_i\beta_i, z_i\in{\mathbb Z}.$$
  
 Note that $f$ is even. It follows from our characterization of the periods of $f$ and Lemma~\ref{2a} that the numbers $a$ such that $f(x-a)$ is even are exactly 
those of the form $$a=\sum_{i=1}^nz_i\beta_i, z_i\in{\mathbb Z}$$ i.e., 
$f(x-a)$ is even exactly when $a\in{\mathcal T}$.

Denote the group of periods of $f$ by ${\mathcal P}$. Thus we have seen that ${\mathcal P}\cong(2{\mathbb Z})^n$. Then $${\cal T}/{\cal P}\cong {\mathbb Z}^n/(2{\mathbb Z})^n\cong {\mathbb Z}_2^n,$$ so that
$$|{\cal T}/{\cal P}|=2^n.$$\end{proof}

\begin{theorem}If $f$ has a finite number $m$ of distinct even translates, then $m=2^n$ for some $n$.
\end{theorem}  
\begin{proof} In this case ${\cal P}$ and ${\cal T}$ must be finitely-generated Abelian groups, and ${\cal T}/{\cal P}\cong {\mathbb Z}_2^n$, where $n$ is the dimension of ${\cal T}/{\cal P}$ as a vector space over ${\mathbb Z}_2$. Thus
$$|{\cal T}/{\cal P}|=|\{(z_1,z_2,\ldots,z_n):z_i\in{\mathbb Z}_2\}|.$$
\end{proof}

\begin{theorem}There are real functions with countably many (resp., uncountably many) distinct even translates.
\end{theorem}  
		\begin{proof} It is well-known that ${\mathbb R}$ has 				uncountable Hamel dimension over ${\mathbb Q}$, and 			choosing a countable (resp., uncountable) independent 			set as a Hamel basis for a vector space gives the result.
		\end{proof}

\section{Conclusion}\label{concl}
In this paper, we have shown that, for any antimorphic involution $\theta$, the number of distinct $\theta$-palindromes in the set of all $\theta$-conjugates of a word is at most five. We have also obtained a sharp bound for this number when $w$ is a square. Furthermore, we have provided an alternative solution to the original problem posed by Guo et al. using translations of even periodic functions on $\mathbb{R}$. 

However, it remains unknown whether there exists a word $w \notin \textup{P}_\theta$ such that $C_\theta(w)$ contains five distinct $\theta$-palindromes. Determining whether the upper bound of five is sharp in this setting remains an interesting direction for future research.

\section{Statement of AI Usage}
All work presented in this paper was done by the authors. No artificial intelligence (AI) tools were used to generate any of the reported results.

\bibliographystyle{abbrv}
\bibliography{reference.bib}


\end{document}